\documentclass[11pt, reqno]{amsart}

\usepackage[top=3.75cm, bottom=3cm, left=3cm, right=3cm]{geometry}
\usepackage{amsmath}
\usepackage{amsthm}
\usepackage{amsfonts}
\usepackage{amssymb}
\usepackage{mathtools}
\usepackage{bm}
\usepackage[colorlinks=true, citecolor=citation, urlcolor=citation, linkcolor=reference]{hyperref}
\usepackage{color}
\usepackage[all,cmtip]{xy}
\usepackage{enumitem}
\usepackage{tikz}  
\usepackage{graphicx}
\usepackage{scalerel}
\usepackage{comment}
\usepackage[mathscr]{eucal}
\usepackage{stmaryrd}
\usepackage{quiver}

\definecolor{citation}{rgb}{0,.40,.80}
\definecolor{reference}{rgb}{.80,0,.40}

\numberwithin{equation}{section}

\theoremstyle{plain}
\newtheorem{theorem}{Theorem}[section]
\newtheorem{lemma}[theorem]{Lemma}
\newtheorem{proposition}[theorem]{Proposition}

\theoremstyle{definition}
\newtheorem{definition}[theorem]{Definition}

\makeatletter
\renewcommand\subsubsection{\@startsection{subsubsection}{3}{\z@}%
  {.5\linespacing\@plus.2\linespacing}
  {.5\linespacing}
  {\normalfont\bfseries}}
\makeatother

\makeatletter
\renewcommand\subsection{\@startsection{subsection}{3}{\z@}%
  {.7\linespacing\@plus.3\linespacing}
  {.6\linespacing}
  {\normalfont\bfseries}}
\makeatother

\makeatletter
\renewcommand\section{\@startsection{section}{3}{\z@}%
  {.5\linespacing\@plus.5\linespacing}
  {.7\linespacing}
  {\normalfont\bfseries\centering}}
\makeatother

\makeatletter
\def\l@subsection{\@tocline{2}{0pt}{2.5pc}{5pc}{}}
\def\l@subsubsection{\@tocline{3}{0pt}{4pc}{6pc}{}}
\makeatother

\usepackage[backend=biber, style=numeric]{biblatex}
\begin{document}

\title{Special Low Codimension Loci in Moduli of Degree d Surfaces}

\author{Vidhu Adhihetty}
\address{Department of Mathematics, Columbia University, New York, NY 10027 \smallskip}
\email{vma2129@columbia.edu}


\begin{abstract} 
We show that there are only finitely many Noether-Lefschetz loci in the moduli of degree 5 surfaces in $\mathbb{P}^3_{\mathbb{C}}$ on which the generic Picard rank is larger than 2. We also show that the same is true for degree 6 surfaces, and moreover that there are only finitely many Noether-Lefschetz components of codimension less than $h^{2,0}$. The key inputs are recent developments in the field of atypical intersections developed by Baldi, Klingler, and Ullmo, as well as a key technical result on Mumford-Tate groups of Hodge structures which have indecomposable IVHS.
\end{abstract}

\maketitle
\tableofcontents


\section{Introduction} 

\subsection{Noether-Lefschetz Loci}

Throughout the article, we work over $\mathbb{C}$. We denote by $M_d \subset [\mathbb{P} H^0(\mathbb{P}^3, \mathcal{O}_{\mathbb{P}^3}(d)) / \text{PGL}_4]$ the open subset consisting of smooth degree $d$ surfaces in $\mathbb{P}^3$, modulo automorphisms of the ambient $\mathbb{P}^3$ \footnote{Some surfaces have nontrivial stabilizers under this action, so this space is a Deligne-Mumford stack for $d \geq 3$. This work is interested in codimensions of components, so this stackiness will not matter}. Noether-Lefschetz theory studies the loci of surfaces in $M_d$ where the Picard group is not isomorphic to $\mathbb{Z}$. In more detail, the \textit{Noether-Lefschetz locus} of degree $d$ surfaces in $\mathbb{P}^3$ is the following locus,
\[
NL_d := \{ [X] \in M_d \hspace{1mm} | \hspace{1mm} \mathrm{Pic}(X) \ncong \mathbb{Z}\}
\]

\vspace{2mm}

Solomon Lefschetz proved in the 1920s that a very general point $[X] \in M_d$ satisfies $\mathrm{Pic}(X) \cong \mathbb{Z}$ , see \cite{Lef20}. In particular, $NL_d$ consists of countably many irreducible algebraic subsets. We call the irreducible components \textit{Noether-Lefschetz components}.

\vspace{2mm}

There has been much work on understanding these components. For example, work of Green and Voisin has shown that for any Noether-Lefschetz component $Y \subset NL_d$,

\begin{equation}
    d-3 \leq \text{codim}_{M_d}Y \leq \binom{d-1}{3}
\end{equation}

We remark that $\binom{d-1}{3} = h^{2,0} := \text{dim}_{\mathbb{C}}(H^0(X, \Omega_X^2))$ where $[X]$ is any point in $M_d$.

\vspace{2mm}

The upper bound is the easier inequality to see. Indeed, if one takes a deformation of $[X] \in Y$ which lies in $Y$, then infinitesimally, the class of an additional line bundle $[\mathcal{L}] \in H^{1,1}_{\text{prim}}(X)$ is mapped via the Kodaira-Spencer map to an element in $H^{0,2}(X)$, and it stays Hodge if this element in $H^{0,2}(X)$ is $0$. This is cut out by $h^{2,0}(X) = \binom{d-1}{3}$ conditions (via the perfect pairing given by the polarization).

\vspace{2mm}

We typically expect that these $h^{2,0}$ conditions are independent for $[\mathcal{L}]$, in which case we really do get $\text{codim}_{M_d}Y = h^{2,0}$. However, this is not always the case. This leads us to the following definition,

\begin{definition}
A Noether-Lefschetz component $Y \subset NL_d$ is \textit{exceptional} if $\text{codim}_{M_d}Y < h^{2,0} = \binom{d-1}{3}$. It is \textit{general} if it is not exceptional.
\end{definition}

We remark here that we expect that the locus of surfaces $[X] \in M_d$ where $\text{rank}_{\mathbb{Z}}(\text{Pic}(X)) > 2$ has codimension larger than $h^{2,0}$. This motivates the following definition,

\begin{definition}
A Noether-Lefschetz component $Y \subset NL_d$ is \textit{Picard-exceptional} if the generic Picard rank on $Y$ is larger than 2
\end{definition}

\vspace{2mm}

The theorem we will work towards is the following finiteness statement for exceptional and Picard-exceptional components,

\begin{theorem}\label{thm: finiteness}
    In $M_5$ and $M_6$, there are only finitely many exceptional and Picard-exceptional components
\end{theorem}

\vspace{2mm}

We remark that finiteness of exceptional components in $M_5$ is already known by arguments of Voisin, in \cite{Voisin89}, which classify exceptional components of codimension $d-3$ and $2d-7$ \footnote{When $d = 5$, we have $d - 3 = 2$ and $2d-7 = 3$ and these are all of the options for the codimension of an exceptional component via (1.1)}.

\vspace{2mm}

The work of Baldi-Klingler-Ullmo shows how to interpret these components as certain \textit{atypical} intersections in an appropriate period domain. Namely, we examine the period map
\[
\phi: (M_d)^{\text{an}} \rightarrow D/\Gamma
\]
where $D = G(\mathbb{R})/H$, with $G/\mathbb{Q}$ being the Mumford-Tate group of the polarized Hodge structure of a very general $[X] \in M_d$.
This map is induced from the local system $\text{R}^2f_{*}\underline{\mathbb{Z}}$ where
\[
f: \mathcal{C}_{d} \rightarrow M_d
\]
is the universal family over $M_d$.

\vspace{2mm}

The Noether-Lefschetz components $Y \subset NL_d$ are $\phi^{-1}(D'/\Gamma' \cap \phi(S))^{0}$ where $(G', D') < (G, D)$ is a sub-Hodge datum with $D' = G'(\mathbb{R})/H'$. The superscript $0$ denotes the relevant irreducible component. In the literature, $D'/\Gamma'$ is called a Mumford-Tate subdomain of $D/\Gamma$. In general, for any smooth quasiprojective variety $S$ over the complex numbers with a period map
\[
\phi: S^{\text{an}} \rightarrow D/\Gamma,
\]
an irreducible component of $\phi^{-1}(D'/\Gamma')$, where $(G', D') < (G, D)$ is a sub-Hodge datum of the generic Hodge datum of $S$, is a \textit{special subvariety} of $S$. Such a special subvariety is called a \textit{strict special subvariety} of $S$ if $(G', D')$ is a proper subdatum (i.e. $G'$ and $G$ are not isogeneous). In this context, Noether-Lefschetz loci are strict special subvarieties of $M_d$.

\vspace{2mm}

The main theorem we prove in this paper is the following,
\begin{theorem}\label{thm: maintheorem}
    There are no strict special subvarieties $Z$ of $M_5$ or $M_6$ which satisfy $\text{codim}_{M_d}(Z) < h^{2,0}$ and such that the very general points $[X] \in Z$ satisfy $\text{Pic}(X) \cong \mathbb{Z}$
\end{theorem}

In a later section, we use this theorem, combined with the Geometric Zilber-Theorem of \cite{BKU24a}, to deduce Theorem ~\ref{thm: finiteness}. We are not able to deduce finiteness results of this kind for any $M_d$ for $d \geq 7$ using our methods because we cannot establish Theorem~\ref{thm: maintheorem} in these settings. In fact, for $d = 4k$ with $k$ sufficiently large, Voisin constructs infinitely many exceptional components, see \cite{Voisin91}. The nature of Voisin's examples, which we will not explore in this paper, show that Theorem~\ref{thm: maintheorem} is not true for $d = 4k, k \gg 0$.

\vspace{2mm}

The finiteness results for Picard-exceptional components for $M_5, M_6$ and exceptional components in $M_6$ are new. It is claimed in \cite{BKU24b} that finiteness of exceptional components is known for $M_5, M_6, M_7$ by a result of Voisin, namely by \cite{Voisin89} for $M_5$ and by \cite{Voisin90} for $M_6$ and $M_7$. While finiteness of exceptional components in $M_5$ does follow from Voisin's classification result mentioned above, Voisin's results in \cite{Voisin90} do not imply the same for $M_6$ and $M_7$. Indeed, Voisin's main theorem in \cite{Voisin90} assumes reducedness of the relevant Noether-Lefschetz components, which is not known.

\subsection{Organization of the Paper}

Section 2 will be devoted to recalling some of the basic theory of polarized variations of Hodge structures, and the theory of infinitesimal variations of Hodge structures (hereafter abbreviated by IVHS) as worked out by Carlson and Griffiths in \cite{CG80}.

\vspace{2mm}

In section 3, we then move to showing that there are \textit{no} low codimension subvarieties $Z$ of $M_d$ for both $d = 5$ and $d = 6$ such that the infinitesimal variation of Hodge structure at a very general point of $Z$ is decomposable.

\vspace{2mm}

Following this, in section 4 we invoke a slight variant of a structural result of Landesman, Litt, and Sawin in \cite{LLS25} regarding Lie algebras of Mumford-Tate groups which they derive as an unofficial sub-lemma towards Lemma 5.6 in the same paper. We will give a proof of the variant.

\vspace{2mm}

Thereafter, in section 5 we use results of Goldstein, Guralnick, and Stong in \cite{GGS17} to eliminate certain complex simple Lie algebras from having an irreducible representation of dimension $\text{dim}_{\mathbb{C}}H^2(X, \mathbb{C})$, via an explicit search using a GAP program developed by Skip Garibaldi, see \cite{garibaldi}. We also use the theory of Hodge representations, as explained in \cite{GGK12}, to show that the only Mumford-Tate groups that we get are the ones we expect, namely $SO(2h^{2,0}, h^{1,1}_{\text{prim}} - 1)$.

\vspace{2mm}

Finally, in section 6, we will show how we can use Theorem~\ref{thm: maintheorem} to deduce Theorem~\ref{thm: finiteness} as a corollary using the Geometric Zilber-Pink theorem from \cite{BKU24a}.

\vspace{2mm}

\textbf{Aknowledgments}: The author would like to thank Johan de Jong for suggesting the problem, and for many helpful discussions and guidance during the development of this work. We also thank James Hotchkiss for helpful conversations regarding the algebraic geometry and Hodge theory involved in this work. We thank Daniel Litt for pointing us towards Lemma 5.6 in \cite{LLS25} (re-stated as Lemma~\ref{lemma: LLS} in this work), and general helpful conversations. We also thank Lucas Mason-Brown and Che Shen for helpful conversations regarding representation theory. Finally, we thank Matthew Hase-Liu for helpful comments on an earlier version of this work.

\vspace{2mm}

\textbf{AI Disclosure}: Gemini 3.1 Pro was used to gather details about the representation theory of real Lie groups, as well as references for this information, which were used to check the correctness of these findings. Gemini Carbon was used to proof-read an earlier version of this work. The mathematical ideas were completely human-developed. As always, the author is solely responsible for the correctness of the work.

\vspace{2mm}

\section{A Brief Introduction to Variations of Hodge Structures}\label{section: VHS&IVHS}

\vspace{2mm}

We begin with an abstract definition of polarized variations of Hodge structures,

\vspace{2mm}

\begin{definition}\label{def: HodgeStructure}
    A polarized variation of Hodge structures of weight $n$ on $X = \mathcal{X}(\mathbb{C})$ is a quadruple of data $(\mathcal{V}, \mathcal{F}^{\bullet}\mathcal{V}, \nabla, Q)$ where $\mathcal{V}$ is a holomorphic vector bundle on $X$, $Q: \mathcal{V} \otimes \mathcal{V} \rightarrow \underline{\mathbb{C}}_{X}(-n)$ is the polarization, $\nabla: \mathcal{V} \rightarrow \mathcal{V} \otimes_{\mathcal{O}_{X}}\Omega_{X}^1$ is a flat connection on $\mathcal{V}$, and $\mathcal{F}^{\bullet}\mathcal{V}$ is a holomorphic filtration on $\mathcal{V}$ such that $\nabla(\mathcal{F}^p\mathcal{V}) \subset \mathcal{F}^{p-1}\mathcal{V} \otimes \Omega^1_{X}$, and moreover $Q$ satisfies the Hodge-Riemann relations for each point $s \in X$.
\end{definition}

The standard example to keep in mind, and the only one which will be relevant for us, is when we have $f: Y \rightarrow X$ a smooth and projective morphism of smooth varieties, and $\mathcal{V} := R^if_{*}\Omega^\bullet_{Y/X}$ is the derived pushforward of the relative deRham complex on $Y$, and the filtration is the naive filtration on $\mathcal{V}$ induced by the pushforward of the truncated deRham complexes, and the polarization is the one induced by a relative polarization coming from the projectivity of the fibres of $f$. The flat connection is the standard Gauss-Manin connection which is induced by differentiating forms. The polarization here is induced from cup product. See \cite{CGGH83} for a more detailed discussion.

\vspace{2mm}

We remark that on stalks, the filtration splits canonically, but not necessarily holomorphically, and in fact we have $\mathcal{F}^p\mathcal{V}_s \cap \overline{F^q\mathcal{V}_s} = H^{p, q}(Y_s)$ where $s \in X$.

\vspace{2mm}

A \textit{period domain} is a classifying space of sorts for Hodge structures. More precisely, $\mathcal{D}$ is an analytic open subset of a closed subvariety of a product of Grassmanians $\Pi_{p=1}^{n}\text{Gr}(\text{dim}_{\mathbb{C}}F^pV ,\text{dim}_{\mathbb{C}}V)$. The closed subvariety comes from requiring $F^{p+1}V \subset F^pV$, and the analytic open conditions are the Hodge-Riemann relations.

\vspace{2mm}

We also have the notion of a Mumford-Tate group $G$ of a $\mathbb{Q}$-Hodge structure $\mathbb{V}$. For our purposes (and because it is a perfectly good definition), we have the following,

\begin{definition}
    The \textit{Mumford-Tate group} $G$ of the pure polarized $\mathbb{Q}$-Hodge structure $(\mathbb{V}, Q)$ is the unique $\mathbb{Q}$-algebraic group in $\text{Aut}(\mathbb{V}, Q)$ which stabilizes all Hodge tensors (i.e. all Hodge classes in $T^{n,m}(\mathbb{V}) := \mathbb{V}^{\otimes n} \otimes (\mathbb{V}^{\vee})^{\otimes m}$ where $\mathbb{V}^{\vee}$ denotes the dual Hodge structure, and the Hodge structure on the tensor product)
\end{definition}

\vspace{2mm}

We will also need the theory of IVHS. In the geometric setting outlined after Definition~\ref{def: HodgeStructure}, an IVHS simply is the data of how the Hodge structure $H^i(Y_s, \mathbb{C})$ changes when one moves infinitesimally in any direction in $T_sX$ on the base. We will be content with this description for our purposes. See \cite{CG80} and \cite{CGGH83} for more detailed and general discussions. 

\vspace{2mm}

The theory of IVHS for hypersurfaces in $\mathbb{P}^{n+1}_{\mathbb{C}}$ is explicitly given by Jacobian rings, and proofs of the claimed isomorphisms in this section can be found in \cite{CG80}. If we have $X = V(F) \subset \mathbb{P}^{n+1}_{\mathbb{C}}$ a smooth hypersurface, where $F(x_0, ..., x_{n+1}) \in \mathbb{C}[x_0, ..., x_{n+1}]$ is a homogeneous polynomial of degree $d$, then the primitive middle Hodge structure of $X$,

\[
H^{n}_{\text{prim}}(X, \mathbb{C}) = \bigoplus_{p+q = n}H^{p,q}_{\text{prim}}
\]
is given by certain graded pieces of the Jacobian ring with its natural grading as a polynomial algebra. Specifically,

\[
H^q(X, \Omega_{X}^{p}) \cong R(X)_{(n + 1 - p)d - n - 2}
\]
where $R(X) = \mathbb{C}[x_0, ... ,x_{n+1}]/(\partial F/\partial x_0, ..., \partial F/\partial x_{n+1})$.

\vspace{2mm}

Moreover, if we have a family of degree $d$ hypersurfaces in $\mathbb{P}^{n+1}_{\mathbb{C}}$, $f: \mathcal{X} \rightarrow S$, there is the associated Kodaira-Spencer map,
\[
\kappa: T_{s}S \rightarrow H^1(X_s, TX_s)
\]
and we have a canonical isomorphism $\text{Def}: H^1(X_s, TX_s) \cong R(X_s)_d$ so that letting $W_s = \text{im}(\text{Def } \circ  \kappa)$, the natural map given by contraction
\[
\text{im}(\kappa) \otimes H^{q}(X_s, \Omega^p_{X_s}) \rightarrow H^{q+1}(X_s, \Omega^{p-1}_{X_s})
\]
is identified with the natural multiplication map,
\[
W_s \otimes R(X_s)_{(n + 1 - p)d - n - 2} \rightarrow R(X_s)_{(n + 2 - p)d - n - 2}
\]

\vspace{2mm}

In particular, for our case of surfaces in $\mathbb{P}^3_{\mathbb{C}}$, the data of an IVHS is given by a triple of finite dimensional vector spaces and maps between them,
\[\begin{tikzcd}
	{R(X_s)_{d-4}} & {R(X_s)_{2d-4}} & {R(X_s)_{3d-4}}
	\arrow["{W_s}", from=1-1, to=1-2]
	\arrow["{W_s}", from=1-2, to=1-3]
\end{tikzcd}\]

corresponding to
\[\begin{tikzcd}
	{H^{2,0}(X_s)} & {H^{1,1}_{\text{prim}}(X_s)} & {H^{0,2}(X_s)}
	\arrow["{T_{s}S}", from=1-1, to=1-2]
	\arrow["{T_{s}S}", from=1-2, to=1-3]
\end{tikzcd}\]

\vspace{2mm}

\section{Simplicity of IVHS and $\mathbb{Q}-$Hodge Structures}

\vspace{2mm}

\subsection{Simplicity of IVHS}

Let $f: \mathcal{C}_{d} \rightarrow M_d$ be the universal family of smooth hypersurfaces of degree $d$ in $\mathbb{P}^3_{\mathbb{C}}$. Consider the $\mathbb{Q}-$local system, $\mathbb{V} = (R^2f_{*}\underline{\mathbb{Q}})_{\text{prim}}$. This local system underlies a canonical polarized variation of Hodge structures coming from the Hodge structures of the degree $d$ surfaces which form the fibers of $f$. It also underlies an IVHS for each point $s \in M_d$, as explained in section~\ref{section: VHS&IVHS}. We now show that for $d = 5$ and $d = 6$, the IVHS is indecomposable at a very general point of $M_d$ in low codimension. Specifically, we show

\begin{proposition}\label{prop: lowcodim}
    Let $d \in \{5, 6\}$ and let $z \in M_d$ be a point such that $\text{Pic}(X_z) \cong \mathbb{Z}$. Then, there is no subvariety $Z \subset M_d$ containing $z$ which satisfies $\text{codim}_{M_d}(Z) < h^{2,0}$ \textit{and} whose IVHS at $z$, when restricted to $Z$, splits as a nontrivial direct sum $V_1 \oplus V_2$ with both $V_1$ and $V_2$ having nonzero elements in the $(2,0)$-piece.
\end{proposition}

\vspace{2mm}

\vspace{2mm}

Let us assume, for the sake of contradiction, that we do have such a splitting of the IVHS into a nontrivial direct sum $V_1 \oplus V_2$. Without loss of generality, let us assume that $r = \text{dim}_{\mathbb{C}}(V_{1,\mathbb{C}}^{1,1}) \leq \text{dim}_{\mathbb{C}}(V_{2,\mathbb{C}}^{1,1})$. We have an induced map,
\[
\iota: V_{1, \mathbb{C}}^{2,0} \otimes T_{z}Z \rightarrow V_{1, \mathbb{C}}^{1,1}
\]

and so for any $l \in V_{1, \mathbb{C}}^{2,0}$, we get an induced map,
\[
v = \iota(-\otimes l): T_{z}Z \rightarrow V_{1, \mathbb{C}}^{1,1}
\]

Let $k = \text{dim}_{\mathbb{C}}(T_{z}Z)$. Then, $\text{dim}_{\mathbb{C}}(\text{ker}(v)) \geq k - r$. So, there are at least $k-r$ linearly independent elements $\gamma_1, ..., \gamma_{k-r} \in T_{z}Z$ such that $v(\gamma_{i}) = 0$. Using the Jacobian ring description explained in section 1.4, we therefore have $\gamma_1, ..., \gamma_{k-r} \in R_d$ such that
\begin{equation}
    l\gamma_{i} = 0 \in R_{2d-4}
\end{equation}

\vspace{2mm}

Let $\tilde{\gamma_i}$ be lifts of $\gamma_i$ to $S_d = \mathbb{C}[x_0, ..., x_3]_d$, the degree $d$ piece of the polynomial ring. Similarly, let $\tilde{l}$ be a lift of $l$ to $S_{d-4} = \mathbb{C}[x_0, ..., x_3]_{d-4}$. Equation (2.1) lifted to $S$ gives,
\begin{equation}
    \tilde{l}\tilde{\gamma_i} = \sum_{j=0}^{j=3}g_{ij}\cfrac{\partial F}{\partial x_j}
\end{equation}
for each $i \in \{1, ..., k-r\}$ with $g_{ij} \in \mathbb{C}[c_0, ..., x_3]_{d-3}$.

\vspace{2mm}

We now need a lemma on base-point free linear systems in $\mathbb{P}^n$.

\begin{lemma}\label{lemma: Bertini-argument}
Let $Y$ be a (possibly reducible) subvariety of $\mathbb{P}_{\mathbb{C}}^n$, and let $W \subset H^0(\mathbb{P}^n, \mathcal{O}(s))$ be a base-point free linear system. Consider $m$ distinct points $y_1, ..., y_m$ in the $m$ distinct irreducible components of $Y$. There is a $w \in W$ such that $V(w)$, considered as a reduced closed subscheme, does not contain $y_1, ..., y_m$. In particular, $\text{dim}(V(w) \cap Y) < \text{dim}(Y)$.
\end{lemma}

The proof is a standard use of Bertini's theorem, but we present it for completeness.

\begin{proof}
    Notice that because $W$ is base-point free, the locus of $[w] \in \mathbb{P}(W)$ such that $V(w)$ contains $y_i$ has codimension at least 1. Let us label these loci $L_i$. Furthermore, as $W$ is base-point free, the generic member $[w] \in \mathbb{P}(W)$ is smooth. So, the non-smooth locus, labeled $NS_{W}$, also has codimension at least 1. Therefore, we can find $[w] \in \mathbb{P}(W)$ which is not in $NS_{W} \cup L_1 \cup ... \cup L_m$, which therefore satisfies our requirements.
\end{proof}

\vspace{2mm}

Note that $W = \text{span}_{\mathbb{C}}(\frac{\partial F}{\partial x_0}, ..., \frac{\partial F}{\partial x_3})$ is base-point free since $F$ is smooth. Indeed, suppose for the sake of contradiction that there were $x \in \mathbb{P}^3_{\mathbb{C}}$ such that $\frac{\partial F}{\partial x_i}(x) = 0$ for all $i \in \{0, ..., 3\}$. Then, by the Euler relation,
\begin{equation}
    dF(x_0, ..., x_3) = \sum_{j=0}^{j=3}x_j\frac{\partial F}{\partial x_j}
\end{equation}
we would have that $F(x) = 0$ as well, contradicting $(\frac{\partial F}{\partial x_0}, ..., \frac{\partial F}{\partial x_3}, F)$ being a regular sequence.

\vspace{2mm}

Therefore, letting $Y = V(\tilde{l})$ in the lemma above, we can find $w_1 \in W = (\frac{\partial F}{\partial x_0}, ..., \frac{\partial F}{\partial x_3}) \subset H^0(\mathbb{P}^3, \mathcal{O}(d-1))$ such that $\text{dim}(V(w_1) \cap Y) < \text{dim}(Y)$. We can iterate this process with $Y = V(w_1) \cap V(\tilde{l})$ to find $w_2 \in W$ and then $w_3 \in W$ such that,
\[
    \text{dim}(V(w_1) \cap V(w_2) \cap V(w_3) \cap V(\tilde{l}
    )) < \text{dim}(V(w_1) \cap V(w_2) \cap V(\tilde{l}
    ))
\]
\[
    \text{dim}(V(w_1) \cap V(w_2) \cap V(\tilde{l}
    )) < \text{dim}(V(w_1) \cap V(\tilde{l}
    )) 
\]    
\[
    \text{dim}(V(w_1) \cap V(\tilde{l}
    )) < \text{dim}(V(\tilde{l}
    ))
\]
Since $\text{dim}(V(\tilde{l})) = 2$, we find that,
\[
\text{dim}(V(w_1) \cap V(w_2) \cap V(w_3) \cap V(\tilde{l}
)) < 0
\]
Therefore, $(w_1, w_2, w_3, \tilde{l})$ forms a regular sequence.

\vspace{2mm}

Now, we can take $w_0 \in W$ such that $\text{span}_{\mathbb{C}}(w_0, ..., w_3) = W$. Let us rewrite equation (2.2) as,
\begin{equation}
    \tilde{l}\tilde{\gamma_i} = \sum_{j=0}^{j=3}G_{ij}w_j
\end{equation}
for each $i \in {1, ..., k-r}$ where $G_{ij} \in S_{d-3}$.

Note that we may assume none of the $G_{ij}$ are non-zero multiples of $\tilde{l}$. Indeed, if for any $i_0,j_0$ we have $G_{i_0j_0} = \tilde{l}P$, then equation (2.4) can be rewritten as,
\[
\tilde{l}(\tilde{\gamma_{i_0}} - P\frac{\partial F}{\partial x_{j_0}}) = \sum_{j \neq j_0} G_{i_0j}\frac{\partial F}{\partial x_j}
\]
We have that $\tilde{\gamma_{i_0}} - P\frac{\partial F}{\partial x_{j_0}} = \tilde{\gamma_{i_0}}$ in $R_{d}$, in which case we replace $\tilde{\gamma_{i_0}}$ with $\tilde{\gamma_{i_0}} - P\frac{\partial F}{\partial x_{j_0}}$ as a lift of $\gamma_{i_0}$.

\vspace{2mm}

We also note that $\text{dim}_{\mathbb{C}}(S_{d-3}) = \binom{d}{3}$, and also the subspace of $S_{d-3}$ of polynomials divisible by $\tilde{l}$ has dimension equal to $4$, as it is the image of,
\[
\times \tilde{l}: S_1 = \mathbb{C}[x_0, ..., x_3]_1 \rightarrow S_{d-3}
\]
which is an injective map.

\vspace{2mm}

If $k-r > \binom{d}{3} - 4$, then by taking $\mathbb{C}-$linear combinations of (2.4) over all $i \in \{1, ..., k-r\}$, we can arrange for the coefficient $G_{i0}$ of $w_0$ to be a multiple of $\tilde{l}$, and hence find some nontrivial $\tilde{\gamma} \in S_d$ such that,

\begin{equation}
    \tilde{l}\tilde{\gamma} = G_{1}w_1 + G_2w_2 + G_3w_3
\end{equation}

\vspace{2mm}

However, recall that we arranged for $(\tilde{l}, w_1, w_2, w_3)$ to be a regular sequence. Therefore, all relations among $(\tilde{l}, w_1, w_2, w_3)$ must be generated by the Koszul relations. Hence, we have that $\tilde{\gamma}$ is a linear combination of elements of the form $P_kw_k$ where $P_k$ are polynomials in $S = \mathbb{C}[x_0, ..., x_3]$. Since $w_i \in  W = \text{span}_{\mathbb{C}}(\frac{\partial F}{\partial x_0}, ..., \frac{\partial F}{\partial x_3})$, this means that $\tilde{\gamma}$ is in the Jacobian ideal $J = (\frac{\partial F}{\partial x_0}, ..., \frac{\partial F}{\partial x_3})$ for $F$, and hence is equivalent to $0$ in $R = S/J$. But since $\tilde{\gamma}$ is a $\mathbb{C}$-linear combination of the original $\tilde{\gamma_i}$, we find that there is a nontrivial $\mathbb{C}$-linear combination of the $\gamma_i \in R_d$ which is equal to $0$, which contradicts them being linearly independent.

\vspace{2mm}

It remains to check that $k - r > \binom{d}{3} - 4$ for $d = 5,6$, and indeed we have $r \leq \frac{1}{2}h^{1,1}_{\text{prim}}(X_z) = \frac{1}{2}\text{dim}_{\mathbb{C}}R(F)_{2d-4}$, and $k > \text{dim}_{\mathbb{C}}T_zM_d - h^{2,0}(X_z) = \text{dim}_{\mathbb{C}}R(F)_d - \binom{d-1}{3}$. In each $M_d$ for fixed $d \in \{5, 6\}$, all of the quantities here are the same no matter which $X = V(F)$ smooth surface of degree $d$ one chooses, and so we may work with the Fermat surface $F = x_0^d + ... + x_3^d$. In this case, the Jacobian ideal is $J = (x_0^{d-1}, ..., x_3^{d-1})$, and one can compute $\text{dim}_{\mathbb{C}}(R(F)_{2d-4}) = \binom{2d-1}{3} - 4\binom{d}{3}$ using stars and bars, for example. Similarly, we can compute that $\text{dim}_{\mathbb{C}}(R(F)_{d}) = \binom{d+3}{3} - 16$. In both cases, we can compute that we have $k-r > \binom{d}{3} - 4$ for $d = 5,6$. This shows that the IVHS is indecomposable with both pieces having nontrivial $(2,0)$-pieces in low codimension at a very general point $z \in M_d$ where $\text{Pic}(X_z) \cong \mathbb{Z}$.

\vspace{2mm}

\subsection{Irreducibility of Hodge structures}\label{subsection: irreducibility}

\vspace{2mm}

 We now claim that the representation of the Mumford-Tate $G_{z, \mathbb{Q}}$ at a very general point $z \in Z$ inducing the rational Hodge structure $H^2_{\text{prim}}(X_z, \mathbb{Q})$ must be irreducible, where $Z$ is a subvariety of $M_d$ for which $\text{Pic}(X_z) \cong \mathbb{Z}$ and $\text{codim}_{M_d}Z < h^{2,0}$. Indeed, suppose for the sake of the contradiction that it is reducible. Then, by semisimplicity of the category of polarized Hodge structures, the representation splits as a direct sum $\mathbb{V}_1 \oplus \mathbb{V}_2$ of nontrivial Hodge structures, and each Hodge structure $\mathbb{V}_i$ has more than one nontrivial Hodge-graded summand (since otherwise $X_z$ would have Picard rank at least 2). This means that the representation of the rational Mumford-Tate group $\phi: G_{z,\mathbb{Q}} \rightarrow \text{GL}(\mathbb{V}_{z})$ is a nontrivial direct sum.

But we have, by \cite{LLS25}, that the IVHS structure on $z \in Z$ is given by a representation of $T_{z}Z \rtimes \mathbb{G}_{m}$ on $\mathbb{V}_{z} \otimes \mathbb{C}$, which acts through a morphism,
\[
T_{z}Z \rtimes \mathbb{G}_{m} \rightarrow G_{z, \mathbb{C}}
\]

Thus, we see that the IVHS at $z \in Z$ would be decomposable into summands which have nontrivial $(2,0)$-pieces, which we showed in Proposition~\ref{prop: lowcodim} is not true. Therefore, the very general $\mathbb{Q}$-Hodge structure on $Z$ is irreducible.

\vspace{2mm}

Let us now consider $D = \text{End}_{\mathbb{Q}-HS}(\mathbb{V}_{z, \mathbb{Q}})$ for a very general point $z \in Z$. Then, $D$ is a central simple division algebra over $\mathbb{Q}$. Let $K = Z(D)$ be the center of $D$, which is a number field over $\mathbb{Q}$ of degree $[K: \mathbb{Q}] = d$. So, $\mathbb{V}_{z, \mathbb{Q}}$ inherits an action by $K$ which respects the $\mathbb{Q}$-Hodge structure. We have the following decomposition of $\mathbb{C}$-Hodge structures when we base-change to $\mathbb{C}$,
\begin{equation}
\mathbb{V}_{z, \mathbb{Q}} \otimes_{\mathbb{Q}} \mathbb{C} = \prod_{\sigma: K \hookrightarrow \mathbb{C}} V_{\sigma}
\end{equation}
where on each $V_{\sigma}$, $K$ acts through the embedding $\sigma: K \hookrightarrow \mathbb{C}$.

For at least one $\sigma$ $V_{\sigma}$ has a nontrivial $(2, 0)$ piece in its Hodge decomposition. Proposition~\ref{prop: lowcodim} tells us that only one $V_{\sigma}$ can have a nontrivial $(2, 0)$ piece. Let us fix this specific $\sigma$, so that the $(2,0)$ piece of $V_{\sigma}$ has dimension at least $h^{2,0}$. The arguments from the proof of that same proposition further imply that the $(1,1)$ piece $V_{\sigma}$ has dimension strictly greater than $\frac{h^{1,1}_{\text{prim}}}{2}$. Therefore, since $\text{dim}_{\mathbb{C}}(V_{\sigma})$ is independent of $\sigma$, and $\text{dim}_{\mathbb{C}}(V_{\sigma}) > h^{2,0} + \frac{h^{1,1}_{\text{prim}}}{2}$, we find by summing up the dimensions of the $V_{\sigma}$,
\begin{equation}
    d(h^{2,0} + \frac{h^{1,1}_{\text{prim}}}{2}) < 2h^{2,0} + h^{1,1}_{\text{prim}}
\end{equation}
So, we see that $d = [K: \mathbb{Q}] = 1$, that is the center of $D$ is $\mathbb{Q}$.

\vspace{2mm}

As a result, we find that $D \otimes_{\mathbb{Q}} \mathbb{C} \cong M_{r}(\mathbb{C})$ for some $r$. We claim that $r = 1$. Indeed, if $r > 1$, then we have a decomposition of $\mathbb{C}$-Hodge structures
\begin{equation}
    \mathbb{V}_{z, \mathbb{C}} \cong \bigoplus_{i=1}^{r} V_{i}
\end{equation}
by taking the images of the projectors $E_{ii} \in M_{r}(\mathbb{C})$. Moreover, each of the $V_{i}$ are isomorphic as $\mathbb{C}$-Hodge structures, and hence have the same Hodge numbers. In particular, each of the $V_{i}$ have nontrivial $(2,0)$ pieces. Therefore, $r > 1$ would contradict Proposition~\ref{prop: lowcodim}. So, $r = 1$, and so $\text{End}_{G_{z, \mathbb{C}}}(\mathbb{V}_{z, \mathbb{C}}) = D \otimes_{\mathbb{Q}} \mathbb{C} \cong \mathbb{C}$. This implies that the $\mathbb{C}$-Hodge structure is irreducible as well. So, the representation $G_{z, \mathbb{C}} \rightarrow GL(\mathbb{V}_{z, \mathbb{C}})$ is irreducible. In particular, the representation of the complexified Lie algebra $\mathfrak{g}_{Z}$ is also irreducible.

\vspace{2mm}

\section{Structure of $\mathfrak{g}$}

\vspace{2mm}

Here we use a slight variant of a lemma from \cite{LLS25} to show that the Lie algebra of the Mumford-Tate group at a very general point $z \in Z \subset M_d$ where $\text{codim}_{M_d}Z < h^{2,0}$ is a direct sum of at most 2 simple Lie algebras and a trivial Lie algebra. The lemma in their paper actually shows more about the Lie algebra of the monodromy group and works with $K$-variations of Hodge structures where $K$ is a number field, but we will only be concerned with $\mathbb{Q}$-variations of Hodge structures and the weaker structure of the Lie algebra of the Mumford-Tate group.

\vspace{2mm}

Before we state the lemma, we introduce some notation which follows the notation in \cite{LLS25}. Given a $\mathbb{Q}$-variation of Hodge structures $\mathbb{V}$ on $Z$ and $z \in Z$ a smooth point of $Z$, the associated IVHS at $z \in Z$ is $\text{GH}_z(\mathbb{V}) := \bigoplus_{i \in \mathbb{Z}}[F^i(\mathbb{V}_z \otimes_{\mathbb{Q}} \mathbb{C}) / F^{i+1}(\mathbb{V}_{z} \otimes_{\mathbb{Q}} \mathbb{C})]$ which naturally admits commuting degree -1 linear actions by elements of $T_zZ$. We will also need the following definition which is common in the literature,

\begin{definition} 
    The \textit{level} of IVHS $\text{GH}_{z}(\mathbb{V})$ the maximum of $|i - j|$ such that $F^i(\mathbb{V}_z \otimes_{\mathbb{Q}} \mathbb{C}) / F^{i+1}(\mathbb{V}_{z} \otimes_{\mathbb{Q}} \mathbb{C})$ and $F^j(\mathbb{V}_z \otimes_{\mathbb{Q}} \mathbb{C}) / F^{j+1} (\mathbb{V}_{z} \otimes_{\mathbb{Q}} \mathbb{C})$ are both nontrivial.
\end{definition} 
\noindent In effect, the level is the largest width of nonzero Hodge numbers of a Hodge structure. We now state the lemma,

\begin{lemma}[\cite{LLS25}, Lemma 5.6]\label{lemma: LLS}
    Let $z \in Z$ be a smooth point of $Z$, and $\mathbb{V}$ a pure $\mathbb{Q}$-variation of Hodge structures on $Z$. Suppose $\mathbb{V}$ has at most $k+1$ nonvanishing Hodge numbers and that the representation of the complexified Lie algebra of the Mumford-Tate group $\mathfrak{g}_{\mathbb{C}}$ acts irreducibly on $\mathbb{V}_{\mathbb{C}}$. Then, either the associated IVHS at $z$, $\text{GH}_{z}(\mathbb{V})$ is decomposable into a direct sum of IVHS $I_1 \oplus I_2$ such that $I_1$ and $I_2$ have the same level, or the Lie algebra of the Mumford-Tate group $\mathfrak{g}_{\mathbb{C}}$ has at most $k$ simple factors.
\end{lemma}
\noindent The proof presented below is small modification of the proof of the referenced lemma in \cite{LLS25}.

\begin{proof}
    Since $G$ is reductive (being the complexification of the Mumford-Tate group of a polarizable Hodge structure), the adjoint representation $\mathfrak{g}$ is semisimple, and hence splits as $\mathfrak{g}_1 \oplus ... \oplus \mathfrak{g}_n \oplus \mathfrak{c}$ where $\mathfrak{g}_i$ are simple Lie algebras and $\mathfrak{c}$ is a trivial Lie algebra (i.e. an abelian Lie algebra). Since the $\mathfrak{g}$ representation $\mathbb{V}$ is irreducible, we must have that $\mathbb{V} = \mathbb{V}_1 \otimes ... \otimes \mathbb{V}_n \otimes \tau_{\mathfrak{c}}$ where each $\mathbb{V}_i$ is a nontrivial irreducible $\mathfrak{g}_i$ representation, and $\tau_{\mathfrak{c}}$ is a $1$-dimensional $\mathfrak{c}$ representation. Moreover, each $\mathbb{V}_i$ is a representation of $T_{z}Z \rtimes \mathbb{G}_{m}$. The $\mathbb{G}_{m}$ action on $\mathbb{V}_i$ gives a grading, and the $T_{z}Z$ action on $\mathbb{V}_i$ acts by commuting linear maps which shift the degree by -1. 
    
    Let us assume that the IVHS cannot be decomposed into a direct sum $I_1 \oplus I_2$ of IVHS with the same levels. If the $T_{z}Z$ action on $\mathbb{V}_i$ is trivial for any $i$, then the $T_{z}Z \rtimes \mathbb{G}_{m}$ action is only through $\mathbb{G}_{m}$, and so $\mathbb{V}_i$ splits into its distinct graded components which are eigenspaces for the weights of the $\mathbb{G}_m$ representation on $\mathbb{V}_i$. In this case we see that the associated IVHS $\text{GH}_{z}(\mathbb{V})$ splits as a direct sum according to the weight decomposition of $\mathbb{V}_i$, and the summand IVHS have the same Hodge numbers but shifted by a weight $\omega$ of the $\mathbb{G}_m$ representation on $\mathbb{V}_i$. So, the level of the IVHS for all of the summands is the same, which implies that we can find a direct sum decomposition of the IVHS into $I_1 \oplus I_2$ so that $I_1$ and $I_2$ have the same level. This contradicts the assumption at the start of the paragraph, so we must have that the $T_{z}Z$ action on each $\mathbb{V}_i$ must be nontrivial, and hence there must be two vectors in two different graded components for each $\mathbb{V}_i$. That gives at least $n+1$ vectors in $\mathbb{V} = \mathbb{V}_1 \otimes ... \otimes \mathbb{V}_n \otimes \tau_{\mathfrak{c}}$ all in different graded components. But the number of graded components is given by the number of nonvanishing Hodge numbers, and hence $k + 1 \geq n+1$, which implies $n < k + 1$, as required.
\end{proof}

In our case, Proposition~\ref{prop: lowcodim} implies that the IVHS at a very general point of $Z$ cannot have a decomposition into two pieces which both have level $2$. Moreover, by section~\ref{subsection: irreducibility}, the representation of the complexified Lie algebra $\mathfrak{g}_{\mathbb{Z}}$ of the Mumford-Tate group on $\mathbb{V}_{\mathbb{C}}$ is irreducible. Thus, the lemma gives us that $\mathfrak{g}_{Z}$ is of the form $\mathfrak{g}_{Z} = \mathfrak{g}_1 \oplus \mathfrak{g}_2 \oplus \mathfrak{c}$ where $\mathfrak{g}_i$ are simple complex Lie algebras, with $\mathfrak{g}_2$ potentially being trivial, and $\mathfrak{c}$ being a trivial Lie algebra. 

\vspace{2mm}

We now claim that, in fact, $\mathfrak{g}_2$ must be trivial. That is, $\mathfrak{g}$ is the direct sum of a single simple nontrivial Lie algebra and a trivial Lie algebra. Indeed, if $\mathfrak{g}_2$ were nontrivial, then $\mathbb{V} = \mathbb{V}_1 \otimes \mathbb{V}_2 \otimes \tau_{\mathfrak{c}}$ where as in the proof of the lemma above, $\mathbb{V}_i$ is an irreducible representation of $\mathfrak{g}_i$ and $\tau_{\mathfrak{c}}$ is an irreducible 1-dimensional representation of $\mathfrak{c}$. As in the proof of the lemma, we have that each $\mathbb{V}_i$ admits an action of $T _zZ \rtimes \mathbb{G}_m$ such that each $\mathbb{V}_i$ admits more than one graded component. A necesssary condition for $\mathbb{V}$ to have exactly 3 distinct graded components is if each of $\mathbb{V}_i$ admits exactly two graded components,

\begin{equation}
    \begin{split}
        \mathbb{V}_1 = \mathbb{V}_1^{r_1} \oplus \mathbb{V}_{1}^{r_2}\\
        \mathbb{V}_2 = \mathbb{V}_2^{s_1} \oplus \mathbb{V}_{2}^{s_2}
    \end{split}
\end{equation}

where the superscript is the grading with $r_1, r_2, s_1, s_2 \in \mathbb{Z}$ and $r_1 < r_2, s_1 < s_2$. Moreover, we require that $r_1 + s_2 = r_2 + s_1$. In our case, we also need that 

\begin{equation}
    \text{dim}_{\mathbb{C}}(\mathbb{V}_1^{r_1}) \cdot \text{dim}_{\mathbb{C}}(\mathbb{V}_2^{s_1}) = h^{2,0} = \binom{d-1}{3} = \text{dim}_{\mathbb{C}}(\mathbb{V}_1^{r_2}) \cdot \text{dim}_{\mathbb{C}}(\mathbb{V}_2^{s_2}) 
\end{equation}
and,
\begin{equation}
    \text{dim}_{\mathbb{C}}(\mathbb{V}_1^{r_1}) \cdot \text{dim}_{\mathbb{C}}(\mathbb{V}_2^{s_2}) + \text{dim}_{\mathbb{C}}(\mathbb{V}_1^{r_2}) \cdot \text{dim}_{\mathbb{C}}(\mathbb{V}_2^{s_1}) = h^{1,1}_{\text{prim}} = \binom{2d-1}{3} - 4\binom{d}{3}
\end{equation}

It is an easy to check that for $d = 5,6$, there are no vector spaces $\mathbb{V}_1^{r_1}, \mathbb{V}_1^{r_2}, \mathbb{V}_2^{s_1}, \mathbb{V}_2^{s_2}$ with the required dimensions. Thus, $\mathfrak{g}_2$ must be trivial. So, we can conclude that the Lie algebra of the generic Mumford-Tate group on $Z$ is of the form $\mathfrak{g}_1 \oplus \mathfrak{c}$, where $\mathfrak{g}_1$ is a simple Lie algebra. Moreover, the $\mathfrak{g}$-representation $\mathbb{V} = \mathbb{V}_1 \otimes \tau_{\mathfrak{c}}$ is irreducible where $\mathbb{V}_1$ is an irreducible $\mathfrak{g}_1$ representation and $\tau_{\mathfrak{c}}$ is a 1-dimensional $\mathfrak{c}$ representation. In particular, we see that $\mathfrak{g}_1$ must admit an irreducible Hodge representation of dimension $\text{dim}_{\mathbb{C}}(H^2_{\text{prim}}(X_z, \mathbb{C}))$. In the coming sections, we will show as a result that $\mathfrak{g}_1$ is limited to a very small list of simple Lie algebras.

\vspace{2mm}

\section{Representation Theory for Lie Algebras of Mumford-Tate Groups}

We now show that the only possibilities for the complex Lie algebra of the Mumford-Tate group of $Z$ as above are $\mathfrak{so}(2h^{2,0}(X), h^{1,1}_{\text{prim}}(X))$, where $X$ is either a degree 5 or degree 6 surface in $\mathbb{P}_{\mathbb{C}}^3$. Let us fix our notation for the rest of the article. By $\mathfrak{h}$ we will mean the non-commutative summand of the Lie algebra $\mathfrak{g}_{Z}$ of the Mumford-Tate group of $Z$.

\subsection{Generalities on Hodge Representations}

In this subsection, we recall some of the details regarding Hodge representations we will need to deduce that $\mathfrak{h}$ is isomorphic to $\mathfrak{so}(2h^{2,0}, h^{1,1}_{\text{prim}})$. For more details, see \cite{GGK12}.

\vspace{2mm}

Let us recall the definition of a Hodge representation.

\begin{definition}
    Fix the data of $V$ a vector space over $\mathbb{Q}$ and $Q:V \otimes V \rightarrow \mathbb{Q}$ a nondegenerate bilinear pairing satisfying $Q(u,v) = (-1)^nQ(v,u)$. If $G$ is a semisimple $\mathbb{Q}$-algebraic group, a rational Hodge representation of $G$ is a tuple ($\rho$, $\varphi$) where
    \begin{equation}
        \begin{split}
            \rho: G \rightarrow \text{Aut}(V, Q)\\
            \varphi: \mathbb{U}(\mathbb{R}) \cong S^1 \rightarrow G(\mathbb{R})
        \end{split}
    \end{equation}
    such that $\rho_{\mathbb{R}} \circ \varphi: S^1 \rightarrow \text{Aut}(V_{\mathbb{R}}, Q_{\mathbb{R}})$ endows $(V, Q)$ with a polarized Hodge structure of weight $n$.
\end{definition}

\vspace{2mm}

Note that in our case, the induced representation,
\[
\mathfrak{h} \rightarrow \mathfrak{gl}(H^2_{\text{prim}}(X))
\]
comes from an irreducible Hodge representation. Letting $H$ be the simply connected Lie group with Lie algebra $\mathfrak{h}$, we will denote by $(\rho, \varphi)$ the data of the Hodge representation as detailed above. In particular, taking the associated Lie algebra morphism attached to $\varphi$, we get,
\[
d\varphi: TS^1 \cong \mathbb{R} \rightarrow \mathfrak{h}
\]
and taking the image of $1$, we get a co-character in the Lie algebra of the maximal torus of $H$, $l_{\varphi} \in \mathfrak{t} \subset \mathfrak{h}$.

\vspace{2mm}

This co-character satisfies some nice properties. First, the weight decomposition $V = \bigoplus V_{\omega}$ of $V_{\mathbb{C}} = H^2_{\text{prim}}(X, \mathbb{C})$ coming from $\rho_{\mathbb{C}}$ in equation  (4.1) refines the Hodge decomposition, in the sense that $V_{\omega} \subset V^{p,q}$ for a unique $(p, q)$. The $(p, q)$ associated to the weight $\omega$ specifically satisfies 

\begin{equation}
    l_{\varphi}(\omega) = p - q
\end{equation}
In particular, we get that $l_{\varphi}(w) \in \{-n, ..., n \}$ for all weights $\omega$ appearing in $V_{\mathbb{C}}$ for the representation $\rho_{\mathbb{C}}$.

\vspace{2mm}

Moreover, there are precise arithmetic conditions (modulo 4) that the highest weight of a representation must satisfy in order for $\varphi$ to give a polarized Hodge structure on $V_{\mathbb{Q}}$ (importantly, the Hodge-Riemann bilinear relations must be satisfied, which is why the mod 4 condition appears). See section IV.B in \cite{GGK12} for a more thorough and general treatment of this topic. We will see in section 5.3 how we can use these arithmetic conditions in specific cases to eliminate the possibility of $\mathfrak{h}$ being certain simple Lie algebras.

\subsection{Dimension Constraints}

We detail here the methods we will use to eliminate certain complex simple Lie algebras from being candidates for $\mathfrak{h}_{\mathbb{C}}$, but we leave discussion of the explicit computations to the appendix, where they will be spelled out more carefully.

\vspace{2mm}

As we noted at the end of section 4, we must have that $\mathfrak{h}$ has an irreducible representation of dimension $\text{dim}_{\mathbb{C}}(H^2_{\text{prim}}(X, \mathbb{C})) = b_2(X) - 1$ (here $b_2(X)$ is the $2^{\text{nd}}$ Betti number of $X$). For any smooth degree $d$ surface $X$ in $\mathbb{P}^3_{\mathbb{C}}$, an explicit computation shows that $b_2(X) - 1 = d^3 - 4d^2 + 6d - 3$. For $d = 5$, $b_2(X) - 1 = 52$, and for $d = 6$ this gives $b_2(X) - 1 = 105$.

\vspace{2mm}

Moreover, for $\mathfrak{h}$ to be the complexification of the Lie algebra of the Mumford-Tate group $G$ of our Hodge structure $H^2_{\text{prim}}(X_z, \mathbb{Z})$ (for some very general $z \in Z$), we must have that the Mumford-Tate subdomain $D_{G} \cong G(\mathbb{R})/H$, when considered as a complex submanifold of $D \cong SO(2h^{2,0}, h^{1,1}_{\text{prim}})/U(h^{2,0}) \times SO(h^{1,1}_{\text{prim}})$, is of dimension at least $\text{dim}_{\mathbb{C}}(M_d) - h^{2,0} + 1$, so that this Mumford-Tate subdomain, when pulled back via the period map, is $Z \subset M_d$. This will impose strict lower bounds on the ranks of the simple Lie algebras we consider. Moving forward, we shall refer to the lower bounds attained from this restriction by \textit{rank-lower bound}.

\vspace{2mm}

We will use the GAP program \cite{garibaldi} written by Skip Garibaldi for listing the dimensions of irreducible representations of a certain simple Lie algebra $A_n, B_n, C_n, D_n, E_6, E_7, E_8, F_4, G_2$ up to a \textit{height} $k$. Here, if $V$ is an irreducible representation of some simple Lie algebra $\mathfrak{g}$ which has highest weight $\lambda = a_1\omega_1 + ... + a_n\omega_n$ with $\omega_1,...,\omega_n$ being the fundamental dominant weights of $\mathfrak{g}$, then the \textit{height} of $V$ is $a_1 + ... + a_n$. So, we will use this GAP program to limit the ranks for which we have to check irreducible representations with dominant highest weight of height at least 2. We will then check explicitly for these ranks which Lie algebras have such an irreducible representation of dimension $b_2(X) - 1$.

\vspace{2mm}

\textbf{Important Remark:} Let $d_{\mathfrak{g}}(k)$ be the lowest dimension of an irreducible representation of $\mathfrak{g}$ of height equal to $k$. When the program (specifically the function 'dims') is called for the simple Lie algebra $\mathfrak{g}$ with height parameter $k$, it returns a list of all dimensions of irreducible representations with height less than or equal to $k$, but all of dimension less than or equal to $d_{\mathfrak{g}}(k)$. Note that all irreducible representations of height greater than or equal to $k$ will have dimension greater than or equal to $d_{\mathfrak{g}}(k)$.

\vspace{2mm}

This still leaves us with checking if the height 1 irreducible representations of $\mathfrak{g}_n$ can have dimension $b_2(X) - 1$. Fortunately, the dimensions of these representations are well-documented, for instance in \cite{FH91}, and we can check by explicit computation which $\mathfrak{g}_n$ have a height $1$ irreducible representation of dimension $b_2(X) - 1$. These computations are again left to the appendix.

\vspace{2mm}

Finally, the dimensions of irreducible representations of the exceptional simple Lie algebras $E_6, E_7, E_8, F_4$ and $G_2$ are documented in increasing order of dimension, and we simply refer to these lists to determine if $\mathfrak{h}$ can be any of these exceptional Lie algebras.

\subsection{Case of Degree 5}

By doing the computations listed above (which are explained in more detail in the appendix below), we see that the only possibilities for $\mathfrak{h}$ in the degree $5$ case are $\mathfrak{sl}_{52, \mathbb{C}}$, $\mathfrak{f_4} = \text{Lie}(F_4)$, and $\mathfrak{so}(52, \mathbb{C})$.

\subsubsection{The Case of $\mathfrak{sl}_{52, \mathbb{C}}$}

We begin by showing that $\mathfrak{h}$ cannot be $\mathfrak{sl}_{52, \mathbb{C}}$. Indeed, then the Mumford-Tate group $G_Z$ of $Z \subset M_5$, based changed to $\mathbb{R}$, will be a quotient of $SL(52)_{\mathbb{R}}$, $SU(p, q)$, or $SU^{*}(52)$ by a discrete subgroup, where $p + q = 52$ and $p,q \geq 0$. Note that we cannot have a quotient of $SU(p, q)$ or $SU^{*}(52)$ being $G_{Z, \mathbb{R}}$, because the lowest dimensional real irreducible representation of both of these groups is the fundamental representation, which has dimension $2(p + q) = 104$. Thus, $G_{Z, \mathbb{R}}$ cannot act irreducibly on $H^2_{\text{prim}}(X_z, \mathbb{R})$ for a very general point $z \in Z$. 

\vspace{2mm}

On the other hand, suppose for the sake of contradiction that $G_{Z, \mathbb{R}}$ is a quotient of $SL(52)_{\mathbb{R}}$ by a discrete group. Then, since $G_{Z,\mathbb{R}}(\mathbb{R})$ has a maximal compact torus (see \cite{GGK12}, IV.A.2), so too would $SL(52)_{\mathbb{R}}$, which is not possible. Thus, $G_{Z, \mathbb{R}}$ cannot be a quotient of $SL(52)_{\mathbb{R}}$

\subsubsection{The Case of $\mathfrak{f}_{4, \mathbb{C}}$}

We now move to showing that $\mathfrak{h}$ cannot be $\mathfrak{f}_{4}$. To do this, we use the theory of Hodge representations. Indeed, the unique representation of dimension $52$ for $\mathfrak{f}_4$ is its adjoint representation. We show that this adjoint representation cannot produce a Hodge representation of weight 2, in the sense of Definition 4.1.

\vspace{2mm}

Note that if it did, the co-character $l_{\varphi}$ applied to the roots of $\mathfrak{f}_4$ would have values in $\{2, 0, -2\}$. The positive roots are,
\begin{equation}
    \begin{split}
        \epsilon_i, 1 \leq i \leq 4\\
        \epsilon_i \pm \epsilon_j, (i < j)\\
        \frac{1}{2}(\epsilon_1 \pm \epsilon_2 \pm \epsilon_3 \pm \epsilon_4)
    \end{split}
\end{equation}
We have a base of this root system which is ,
\begin{equation}
    \begin{split}
        \alpha_1 = \epsilon_2 - \epsilon_3\\
        \alpha_2 = \epsilon_3 - \epsilon_4\\
        \alpha_3 = \epsilon_4\\
        \alpha_4 = \frac{1}{2}(\epsilon_1 - \epsilon_2 - \epsilon_3 - \epsilon_4)
    \end{split}
\end{equation}

\vspace{2mm}

See Chapter VI Section 4.9 of \cite{Bour02} for a more precise treatment.

\vspace{2mm}

Now, $F_4$ has 3 real forms. One of these forms is compact, and so we will not need to consider it, as the intersections of the Mumford-Tate domain with compact Mumford-Tate group with $\varphi(M_5)$ is a zero-dimensional set, which is not the case for us (see Theorem III.A.4 in \cite{GGK12}.

\vspace{2mm}

There are two non-compact real forms: \textbf{FI} and \textbf{FII}. For these two real forms, there are precise arithmetic conditions that $l_{\varphi}(\alpha_i)$ must satisfy for the adjoint representation to give a Hodge representation.

\vspace{2mm}

\textbf{FI}:
\begin{equation}
    \begin{split}
        l_{\varphi}(\alpha_i) = 0 \text{ mod } 4, \text{ for } i = 1,2,3\\
        l_{\varphi}(\alpha_4) = 2 \text{ mod } 4
    \end{split}
\end{equation}

\vspace{2mm}

\textbf{FII}:
\begin{equation}
    \begin{split}
        l_{\varphi}(\alpha_i) = 0 \text{ mod } 4, \text{ for } i = 2,3,4\\
        l_{\varphi}(\alpha_1) = 2 \text{ mod } 4
    \end{split}
\end{equation}

\vspace{2mm}

Using the expressions for $\alpha_i$ in terms of $\epsilon_j$, we have,
\begin{equation}
    \begin{split}
        \epsilon_4 = \alpha_3\\
        \epsilon_3 = \alpha_2 + \alpha_3\\
        \epsilon_2 = \alpha_1 + \alpha_2 + \alpha_3\\
        \epsilon_1 = 2\alpha_4 + \alpha_1 + 2\alpha_2 + 3\alpha_3
    \end{split}
\end{equation}

\vspace{2mm}

This implies, for \textbf{FI}, that,
\begin{equation}
    l_{\varphi}(\epsilon_i) = 0 \text{ mod } 4, \text{ for } i = 1,2,3,4
\end{equation}

\vspace{2mm}

Since $\epsilon_1, ..., \epsilon_4$ are roots, we further have that $l_{\varphi}(\epsilon) \in \{-2, 0, 2\}$, and so we see that $l_{\varphi}(\epsilon_1) = ... = l_{\varphi}(\epsilon_4) = 0$. Thus, we see that $l_{\varphi} = 0$ as it is trivial on a basis for the root lattice and, since the weight lattice is equal to the root lattice, also trivial on the weight lattice. Thus, the induced Hodge structure would be a trivial weight $0$ Hodge structure, which is not the case. Therefore, \textbf{FI} cannot be the real form of the Mumford-Tate group of $Z$.

\vspace{2mm}

Similarly, for \textbf{FII}, equations (4.3) give us,
\begin{equation}
    \begin{split}
        l_{\varphi}(\epsilon_1) = l_{\varphi}(\epsilon_2) = 2 \text{ mod } 4\\
        l_{\varphi}(\epsilon_3) = l_{\varphi}(\epsilon_4) = 0 \text{ mod } 4
    \end{split}
\end{equation}
Again, as $\epsilon_i$ are roots, we must have $l_{\varphi}(\epsilon_i) \in \{-2, 0, 2\}$ for $i \in \{1, 2, 3, 4\}$, and hence we see that $l_{\varphi}(\epsilon_3) = l_{\varphi}(\epsilon_4) = 0$, while $l_{\varphi}(\epsilon_1), l_{\varphi}(\epsilon_2) \in \{-2, 2\}$. Since $\epsilon_1 - \epsilon_2$ and $\epsilon_1 + \epsilon_2$ are also both roots, we would then have one of these sums/differences pairing with the cocharacter $l_{\varphi}$ to give $\pm 4$, which would contradict the representation being a weight 2 Hodge structure. Therefore, \textbf{FII} also cannot be the Mumford-Tate group of $Z$.

\subsubsection{The Case of $\mathfrak{so}_{52, \mathbb{C}}$}

The only Lie algebra left to consider is $\mathfrak{so}_{52,\mathbb{C}}$, which has real forms $\mathfrak{so}(p,q)_{\mathbb{R}}$ with $p + q = 52$, and $\text{Lie}(SO^*(52, \mathbb{R}))$. We see that the standard representation of $SO^*(2n, \mathbb{R})$ is of dimension $4n$ (arising as the restriction of scalars of the standard representation coming from the canonical embedding $SO^*(2n, \mathbb{R}) \hookrightarrow SU(n,n)$, see \cite{Knapp02}). But this is too large for the dimension of the irreducible representation we have, and hence we see that a quotient of $SO^*(52, \mathbb{R})$ cannot be the Mumford-Tate group of $Z$.

\vspace{2mm}

Since $\mathfrak{h}$ is the Lie algebra of some Hodge subdatum, we get an injection of Lie algebras $\mathfrak{h} \hookrightarrow \mathfrak{so}(8, 44)$, and since these Lie algebras have the same dimension, we get an isomorphism. Therefore, we see that $(p,q) \in \{(8, 44), (44, 8)\}$, and since $SO(8, 44) \cong SO(44, 8)$, we have that the Mumford-Tate group of $Z$ is forced to be a quotient of $SO(8, 44)$, as required.

\subsection{Case of Degree 6}

Again, by performing the computations listed in section 5.2 (which are actually carried out in the appendix), we find that the only possible complex simple Lie algebras with an irreducible representation of dimension $b_2(X) - 1 = 105$ are $\mathfrak{sl}_{105, \mathbb{C}}, \mathfrak{sp}_{14, \mathbb{C}}, \mathfrak{so}_{15, \mathbb{C}}, \mathfrak{sl}_{14, \mathbb{C}}, \mathfrak{sl}_{15, \mathbb{C}}$, and $\mathfrak{so}_{105, \mathbb{C}}$.

\subsubsection{The Case of $\mathfrak{sl}_{105, \mathbb{C}}$}

In an analogous fashion to the degree 5 case, we see that if $\mathfrak{h} = \mathfrak{sl}_{105, \mathbb{C}}$, then the Mumford-Tate group of $Z$ will be a quotient of $SL(105, \mathbb{R})$ or $SU(p, q)$ for some $p + q = 105$. As before, the fundamental real representation of $SU(p,q)$ has real dimension $2(p+q) = 210$, which is too large to be the real dimension of $H^2_{\text{prim}}(X_z, \mathbb{R})$ for a very general point $z \in Z$. Moreover, if a discrete quotient of $SL(105, \mathbb{R})$ were the Mumford-Tate group of $Z$, then that quotient would contain a compact maximal torus, which would imply that $SL(105, \mathbb{R})$ has a compact maximal torus, which is false. Thus, we can eliminate the complex Lie algebra $\mathfrak{sl}_{105, \mathbb{C}}$ from consideration.

\subsubsection{The Case of $\mathfrak{sp}_{14, \mathbb{C}}$}

We now also eliminate $\mathfrak{sp}_{14, \mathbb{C}}$ from consideration. Indeed, the unique representation of $\mathfrak{sp}(14, \mathbb{C})$ of dimension $105$ is the adjoint representation. In particular, all of the roots of $\mathfrak{sp}(14, \mathbb{C})$ must appear in that representation. The roots are,
\begin{equation}
    \begin{split}
        \pm 2\epsilon_i, \text{ for } 1 \leq i \leq 7\\
        \pm \epsilon_i \pm \epsilon_j, \text{ for } i \neq j
    \end{split}
\end{equation}

\vspace{2mm}

We show that the adjoint representation of $\mathfrak{sp}_{14, \mathbb{C}}$ can never be a Hodge representation of weight 2 (see Section 5.1) for any real form of this Lie algebra. Indeed, if there were a cocharacter $l_{\varphi}$ which made the adjoint representation a Hodge representation of weight 2, then we would have
\begin{equation}
    l_{\varphi}(\alpha_i) \in \{-2, 0, 2\}
\end{equation}

\vspace{2mm}

Since $\pm 2\epsilon_i$ are roots, this implies $l_{\varphi}(\epsilon_i) \in \{-1, 0, 1\}$. Without loss of generality, let us assume $l_{\varphi}(\epsilon_i) \in \{0, 1\}$ (otherwise, replace $\epsilon_i$ by $-\epsilon_i$). If $l_{\varphi}(\epsilon_1) = ... = l_{\varphi}(\epsilon_7) = 1$, then the number of distinct roots $\alpha$ for which $l_{\varphi}(\alpha) = 2$ would be larger than 10. Indeed, all of the roots $2\epsilon_1, ..., 2\epsilon_7$ and the roots $\epsilon_i + \epsilon_j$ would all satisfy $l_{\varphi}(\alpha) = 2$. But by the remarks in section (5.1) this implies that $V_{\mathbb{C}} = H^2_{\text{prim}}(X_{z}, \mathbb{C})$ has Hodge numbers $(h^{2,0}, h^{1,1}_{\text{prim}}, h^{0,2})$ with $h^{2,0} > 10$, which is false as our Hodge numbers are $(10, 85, 10)$. Therefore, we find that $l_{\varphi}(\epsilon_i)$ are not all equal to $1$. But then, if for any $i \neq j$, $l_{\varphi}(\epsilon_i) = 1$ and $l_{\varphi}(\epsilon_j) = 0$, $l_{\varphi}(\epsilon_i + \epsilon_j) = 1$, which contradicts equation (4.2). So, we would have $l_{\varphi}(\epsilon_i) = 0$ for all $i$, and hence the Hodge structure $H^2_{\text{prim}}(X_{z}, \mathbb{Z})$ for some very general $z \in Z$ would only consist of a $(1,1)$ piece, which is not true. Thus, we see that $\mathfrak{sp}(14, \mathbb{C})$ cannot be $\mathfrak{h}$.

\subsubsection{The Case of $\mathfrak{so}_{15, \mathbb{C}}$}

We are also able to eliminate $\mathfrak{so}_{15, \mathbb{C}}$ in an analogous manner. Indeed, the unique representation of $\mathfrak{so}_{15, \mathbb{C}}$ of dimension $105$ is the adjoint representation. We have that the roots of $\mathfrak{so}_{15, \mathbb{C}}$ are 

\begin{equation}
    \begin{split}
        \pm \epsilon_i, \text{ for } 1 \leq i \leq 7\\
        \pm \epsilon_i \pm \epsilon_j, \text{ for } i \neq j
    \end{split}
\end{equation}

Again, if this representation is meant to be a Hodge representation of weight 2, then we can find a cocharacter $l_{\varphi}$ such that without loss of generality, $l_{\varphi}(\epsilon_i) \in \{0, 2\}$. Now, if for $i \neq j$, we have $l_{\varphi}(\epsilon_i) = l_{\varphi}(\epsilon_j) = 2$, then we would have $l_{\varphi}(\epsilon_i + \epsilon_j) = 4$, contradicting the representation being weight 2. Similarly, if for all $i$, $l_{\varphi}(\epsilon_i) = 0$, then $l_{\varphi}$ vanishes on each root, and hence the Hodge structure would be concentrated in the $(1,1)$-piece, which is not true. Therefore, there is a unique $i$ for which $l_{\varphi}(\epsilon_i) = 2$ and for all $j \neq i$, we have $l_{\varphi}(\epsilon_j) = 0$. But then, the roots whose eigenspaces appear in the $(2,0)$-piece of the Hodge decomposition would be $\epsilon_i$ and $\epsilon_i \pm \epsilon_j$ for $j \neq i$. Thus, $h^{2,0}$ would equal $13$, which is not true in this case.

\subsubsection{The Case of $\mathfrak{sl}_{14, \mathbb{C}}$ and $\mathfrak{sl}_{15, \mathbb{C}}$}

We also eliminate the possibility of $\mathfrak{sl}_{14, \mathbb{C}}$ or $\mathfrak{sl}_{15, \mathbb{C}}$ being $\mathfrak{h}$. Again, the only irreducible representations of $\mathfrak{sl}_{14, \mathbb{C}}$ of dimension $105$ have highest weights the fundamental weights $2\omega_2$ and $2\omega_{13}$, which correspond to the irreducible representations $\text{Sym}^2\mathbb{C}^{14}$ and $\text{Sym}^{2}(\mathbb{C}^{14})^{\vee}$ respectively. We claim these representations do not arise from irreducible real representations $V_{\mathbb{R}}$ of any real form of $\mathfrak{sl}_{14, \mathbb{C}}$. Similarly, the only irreducible representations of $\mathfrak{sl}_{15, \mathbb{C}}$ of dimension $105$ have highest weights the fundamental weights $\omega_2$ and $\omega_{13}$, which correspond to the irreducible representations $\bigwedge^2\mathbb{C}^{15}$ and $\bigwedge^{13}(\mathbb{C}^{15})^{\vee}$ respectively. We claim that these representations also do not arise from irreducible real representations of any real form of $\mathfrak{sl}_{15, \mathbb{C}}$.

\vspace{2mm}

Indeed, for a complex Lie algebra $\mathfrak{g}_{\mathbb{C}}$ with a Cartan subalgebra $\mathfrak{t}_{\mathbb{C}}$, there is an action of complex conjugation on the weight space $P$ simply by conjugating the characters of $\mathfrak{t}_{\mathbb{C}}$. If $V_{\mathbb{C}}$ is an irreducible complex representation of $\mathfrak{g}_{\mathbb{C}}$ associated to a dominant highest weight $\lambda$, then for $V_{\mathbb{C}}$ to be the complexification of a real irreducible representation of a real form of $\mathfrak{g}_{\mathbb{C}}$, it is necessary that $\lambda$ is fixed by complex conjugation. In the case of the Lie algebra of a Mumford-Tate group $G$ (considered as a real Lie group after base change to $\mathbb{R}$), $G(\mathbb{R})$ has a compact maximal torus, and the characters are therefore $z_1^{a_1}\cdot ...\cdot z_n^{a_n}$, where $n$ is the rank of $G(\mathbb{R})$ and $z_i = e^{2\pi\theta_i\sqrt{-1}} \in S^1 \subset \mathbb{C}$. Thus, the complex conjugate of the character $z_1^{a_1} \cdot ... \cdot z_n^{a_n}$ is $z_1^{-a_1} \cdot ... \cdot z_n^{-a_n}$.

\vspace{2mm}

In the case of $\mathfrak{sl}_{14, \mathbb{C}}$, the representation $\text{Sym}^2\mathbb{C}^{14}$ has highest weight $2L_1$, and the representation $\text{Sym}^{2}(\mathbb{C}^{15})^{\vee}$ has highest weight $2L_1 + ... + 2L_{13}$. The complex conjugate of $2L_1$ is $-2L_1$, which in the weight space of $\mathfrak{sl}_{14, \mathbb{C}}$ is $2L_2 + ... + 2L_{14}$, since we have the relation $L_1 + ... + L_{14} = 0$ in the weight space of $\mathfrak{sl}_{14, \mathbb{C}}$. This weight is Weyl-equivalent to $2L_1 + ... + 2L_{13}$, which is the highest weight of the representation $\text{Sym}^{2}(\mathbb{C}^{15})^{\vee}$. Similarly, the complex conjugate of $2L_1 + ... + 2L_{13}$ is $-2L_1 - ... - 2L_{13} = 2L_{14} = 2L_{1}$, by acting by the Weyl group. Therefore, these highest weights are swapped by complex conjugation and therefore not fixed. Hence we find that these representations do not descend to real irreducible representations. As a result, we are able to eliminate the possibility of $\mathfrak{h}$ being isomorphic to $\mathfrak{sl}_{14, \mathbb{C}}$.

\vspace{2mm}

Entirely analogously, we find that $\mathfrak{sl}_{15, \mathbb{C}}$ has two representations of dimension $b_2(X) - 1$, namely $\bigwedge^2\mathbb{C}^{15}$ and $\bigwedge^{13}\mathbb{C}^{15}$. These representations have highest weights $L_1 + L_2$ and $L_1 + ... + L_{13}$ respectively. One checks easily that these weights are swapped under complex conjugation, so neither one of these representations comes from a real representation. Thus, we are able to eliminate $\mathfrak{sl}_{15, \mathbb{C}}$ from consideration for $\mathfrak{h}$.

\subsubsection{The Case of $\mathfrak{s0}_{105, \mathbb{C}}$}

The only possibility for $\mathfrak{h}$ is $\mathfrak{so}_{105, \mathbb{C}}$. This Lie algebra has real forms $\mathfrak{so}(p, q)$ with $p + q = 105$. So, the real points of the Mumford-Tate group of $Z$, $G(\mathbb{R})$ are a quotient of $SO(p,q)$, and since this Mumford-Tate domain is associated to a Hodge subdatum of $SO(20, 85)$, we find that $\mathfrak{so}(p, q)$ injects into $\mathfrak{so}(20, 85)$, and they are of the same dimension, so $\mathfrak{so}(p, q) \cong \mathfrak{so}(20, 85)$. Therefore, the real form of $\mathfrak{h}$ is isomorphic to $\mathfrak{so}(20, 85)$.

\vspace{2mm}

So, we see that for both cases $S = M_5$ and $S = M_6$, the Mumford-Tate domain associated to $Z$ (i.e. $\Gamma' \backslash D' \subset \Gamma \backslash D$ such that $Z = \varphi^{-1}(\Gamma' \backslash D')$ for the period map $\varphi: S^{\text{an}} \rightarrow \Gamma \backslash D$) is of the same dimension as the full period domain (i.e. the Mumford-Tate domain with Mumford-Tate group $\text{SO}(2h^{2,0}, h^{1,1}_{\text{prim}})$, and hence $Z$ is not special. This finishes the proof of Theorem ~\ref{thm: maintheorem}.

\section{Finiteness Theorems as a Corollary}

As promised, we establish that there are only finitely many exceptional/Picard-exceptional components in $S = M_5$ and $S = M_6$ \footnote{We re-iterate that finiteness of exceptional components in $M_5$ was already known by a classification result of Voisin in \cite{Voisin89}}. Before proceeding, we need one final definition, which appears in \cite{BKU24a} and \cite{BKU24b},

\begin{definition}
    For a smooth, quasiprojective variety $S$ over $\mathbb{C}$, a special subvariety $Z \subset S$ is \textit{atypical} if 
    \[
    \text{codim}_{D/\Gamma}\phi(Z^{\text{an}}) < \text{codim}_{D/\Gamma}\phi(S^{\text{an}}) + \text{codim}_{D/\Gamma}D'/\Gamma'
    \]
    where $D' = G'(\mathbb{R})/H'$, with $G'/\mathbb{Q}$ being the generic Mumford-Tate group on $Z^{\text{an}}$
\end{definition}
\noindent It is shown in \cite{BKU24b} that exceptional and Picard-exceptional Noether-Lefschetz components are atypical. With this in hand, we are now ready to establish finiteness of exceptional and Picard-exceptional components in $M_5$ and $M_6$.

Suppose there were infinitely many exceptional components $\{ Y_i\}_{i \in \mathbb{N}}$. Let $Z$ be an irreducible component of $\overline{\bigcup_{i \in \mathbb{N}}Y_i}$ which contains infinitely many distinct components $Y_i$. We have that $Z$ is not contained in a Noether-Lefschetz component, and also satisfies,

\begin{equation}
    \text{codim}_{S}(Z) < h^{2,0}
\end{equation}
because exceptional Noether-Lefschetz components themselves satisfy this codimension bound. Therefore, by the Geometric Zilber-Pink theorem of \cite{BKU24a}, $Z$ is itself either a maximal atypical strict special subvariety of $S$, or it is Hodge generic in a special subvariety. The former case contradicts Theorem~\ref{thm: maintheorem}, and the second case would imply (by Theorem~\ref{thm: maintheorem}) that $Z = S$, but then again the Geometric Zilber-Pink theorem implies that the only way this can happen is if the adjoint Mumford-Tate group of $S$ splits as a nontrivial product. However, this would imply that the generic algebraic monodromy group also splits nontrivially, which is false in the case of $S = M_d$ for any $d \geq 5$. Thus, we cannot have infinitely many exceptional components in the case of $S = M_5$ and $S = M_6$.

\vspace{2mm}

Similarly, if there were infinitely many Picard-exceptional components $\{X_i\}_{i \in \mathbb{N}}$, we repeat the same argument with $Z$ now being an irreducible component of $\overline{\bigcup_{i \in \mathbb{N}}X_i}$ containing infinitely many of the components $X_i$. We again notice that $Z$ is not contained in a Noether-Lefschetz component, and moreover also satisfies,
\begin{equation}
    \text{codim}_{S}(Z) < h^{2,0}
\end{equation}
simply because the Picard-exceptional components themselves have codimension $h^{2,0}$, and hence $Z$, containing infinitely many of these components, would have strictly smaller codimension. The same analysis using the Geometric Zilber-Pink theorem provides a contradiction. Therefore, we have finiteness of the number of Picard-exceptional components.

\section{Appendix: Representations of Complex Simple Lie Algebras}

Here we explain how we arrive at the list of options for $\mathfrak{h}_{\mathbb{C}}$ in the case of $M_5$ and $M_6$. We use the techniques mentioned in section 5.2 to reduce the cases we need to check, and then perform a small computation. Specifically, for each family $\{\mathfrak{g}_n\}_{n \in \mathbb{N}}$, we compute the smallest $n$ which satisfies the rank-lower bound, and also compute the largest $n$ for which $\mathfrak{g}_n$ has an irreducible representation $V(\lambda)$ with highest weight $\lambda$ and such that $\text{dim}_{\mathbb{C}}V(\lambda) \leq b_2(X) - 1$. This gives us a list of candidate $n$ for each family, and we can use Garibaldi's GAP program, \cite{garibaldi}, to compute the dimensions of irreducible representations of appropriate height to determine which $\mathfrak{g}_n$ has an irreducible representation of dimension $b_2(X) - 1$. We explain this in detail for the case of $M_5$ now.

\vspace{2mm}

\subsection{The numerology of $M_5$}

\vspace{2mm}

We begin with the family $\{A_n = \mathfrak{sl}_{n+1}\}_{n \in \mathbb{N}}$. Note $\text{dim}(\mathfrak{sl}_{n+1}) = (n+1)^2 - 1$. Since $\text{codim}_{M_5}(Z) < h^{2,0} = 4$ and $\text{dim}(M_5) = 40$, we have $\text{dim}(Z) \geq 37$. Hence, in order for a quotient of a $\mathbb{Q}$-form of $\text{SL}_{n+1}$ to be the Mumford-Tate group of $Z$, we would need $(n+1)^2 - 1 \geq 37$, which implies $n \geq 6$. Thus $n \geq 6$ is our rank-lower bound for the family $\{A_n\}_{n \in \mathbb{N}}$.

\vspace{2mm}

We similarly compute the rank-lower bounds for the families $\{B_n = \mathfrak{so}(2n+1)\}_{n \in \mathbb{N}}$, $\{C_n = \mathfrak{sp}(2n)\}_{n \in \mathbb{N}}$, and $\{D_n = \mathfrak{so}(2n)\}_{n \in \mathbb{N}}$ and find in total,

\begin{table}[ht]
    \centering 
    \caption{Rank-Lower Bound for Each Simple Family in Case $M_5$} 
    \label{tab:my_table} 
    
    \begin{tabular}{|l|r|}
        \hline
        Family &  Rank-Lower Bound \\
        \hline
        $A_n$ & $n \geq 6$ \\ 
        \hline
        $B_n$ & $n \geq 5$\\
        \hline
        $C_n$ & $n \geq 5$\\
        \hline
        $D_n$ & $n \geq 5$\\
        \hline
    \end{tabular}
\end{table}

We now also compute upper bounds on the ranks for each family, beyond each of which $\mathfrak{g}_n$ cannot have an irreducible representation of height larger than 1 and dimension equal to $b_2(X) - 1$. To do so, we use \cite{GGS17} which gives a lower bound for the dimension of an irreducible representation $V(\lambda)$ of $\mathfrak{g}_n$ with highest weight $\lambda$, in terms of the height of $\lambda$. Here, if $\lambda = a_1\omega_1 + ... + a_n\omega_n$ with $\omega_i$ being fundamental weights of $\mathfrak{g}_n$, then the height of $\lambda$ is $a_1 + ... + a_n$.

\vspace{2mm}

In the case of $A_n$, for instance, \cite{GGS17} tells us that when $n > 2$ (which we have in our case), if the height of a highest weight $\lambda$ is $t$, then
\[
\text{dim}(V(\lambda)) \geq \binom{n+t}{n}
\]

This lower bound is increasing in $t$, and for $t = 2$ we find that $\binom{n+2}{n} = \frac{(n+2)(n+1)}{2} \geq b_2(X) - 1 = 52$ implies $n \geq 8$. So, for $n > 8$, all highest weights of height greater than 1 produce irreducible representations of dimension greater than $b_2(X) - 1$.

\vspace{2mm}

We can similarly compute for $B_n, C_n$, and $D_n$ and find,

\begin{table}[ht]
    \centering 
    \caption{Rank-Lower Bound + Height Upper Bound for Each Simple Family in Case $M_5$} 
    \label{tab:my_table} 
    
    \begin{tabular}{|l|c|r|}
        \hline
        Family &  Rank-Lower Bound & Height-2 Upper Bound \\
        \hline
        $A_n$ & $n \geq 6$ & $n \leq 8$ \\ 
        \hline
        $B_n$ & $n \geq 5$ & $n \leq 4$ \\
        \hline
        $C_n$ & $n \geq 5$ & $n \leq 4$\\
        \hline
        $D_n$ & $n \geq 5$ & $n \leq 4$\\
        \hline
    \end{tabular}
\end{table}

\vspace{2mm}

Notice that this table immediately tells us that we can ignore the height greater than 1 irreducible representations of $B_n, C_n$, and $D_n$. For $A_n$, we see that the only possible $n$ for which there can be a height greater than 1 irreducible representation is $6 \leq n \leq 8$. In this range, we again can check that there are no height greater than 2 irreducible representations $V(\lambda)$ of $A_n$ with dimension $\text{dim}(V(\lambda)) \leq b_2(X) - 1$. Using Garibaldi's GAP program, \cite{garibaldi}, we find that for $6 \leq n \leq 8$, there are no $V(\lambda)$ with height of $\lambda$ equal to $2$ and $\text{dim}(V(\lambda)) = b_2(X) - 1 = 52$. Thus, we are only left with checking the height 1 irreducible representations for these families.

\vspace{2mm}

We now check the height 1 irreducible representations of the families $A_n, B_n, C_n$, and $D_n$.

\subsubsection{\textbf{$A_n = \mathfrak{sl}_{n+1}$}} The fundamental weights $\omega_1, ..., \omega_n$ have associated irreducible representations $V(\omega_i) = \bigwedge^i\mathbb{C}^{n+1}$. Now we see that $\text{dim}_{\mathbb{C}}V(\omega_i) = \binom{n+1}{i}$, and we can check that for $n > 9$, $\text{dim}_{\mathbb{C}}(V(\omega_i)) > b_2(X) - 1$ for $2 \leq i \leq n - 1$. For $n < 51$, we have that $\text{dim}_{\mathbb{C}}V(\omega_1) = \text{dim}_{\mathbb{C}}V(\omega_n) = n + 1 < b_2(X) - 1$, which leaves us with the only possibility for $A_n$ being $n = 51$, i.e. $\mathfrak{sl}_{52, \mathbb{C}}$.

\vspace{2mm}

\subsubsection{\textbf{$B_n = \mathfrak{so}_{2n+1}$}} The fundamental weights $\omega_1, ..., \omega_n$ have associated irreducible representations $V(\omega_i) = \bigwedge^{i}\mathbb{C}^{2n+1}$ for $i < n$. $V(\omega_n)$ has dimension $2^n$. Since $b_2(X) - 1 = 52$ is not a power of 2, we can ignore $\omega_n$. Note for $i < n$, $\text{dim}_{\mathbb{C}}V(\omega_i) = \binom{2n+1}{i}$, and so when $n > 4$, we compute and check that $\text{dim}_{\mathbb{C}}V(\omega_i) > b_2(X) - 1$. However, our rank-lower bound for $B_n$ requires $n \geq 5$, and so we can eliminate the representations $V(\omega_2), ..., V(\omega_{n-1})$ from consideration. This leaves the case of $\omega_1$, and we find that $V(\omega_1)$ has dimension $2n+1$, which is odd and hence cannot be equal to $b_2(X) - 1 = 52$. Therefore, we can eliminate $B_n$ for any $n$ from consideration for $\mathfrak{h}_{\mathbb{C}}$.

\vspace{2mm}

\subsubsection{\textbf{$C_n = \mathfrak{sp}_{2n}$}} The fundamental weights $\omega_1, ..., \omega_n$ have associated representations,
\[
V(\omega_i) = \text{ker}\{ \bigwedge^i \mathbb{C}^{2n} \rightarrow \bigwedge^{i-2} \mathbb{C}^{2n} \}
\]
The mapping is the contraction mapping (using the skew-form $Q$ in the definition of $\mathfrak{sp}_{2n}$), and one can check it is surjective. So, we have,
\[
\text{dim}_{\mathbb{C}}V(\omega_i) = \binom{2n}{i} - \binom{2n}{i-2}
\]
Using a Python script, we can check that for $5 \leq n < 26$, none of these $V(\omega_i)$ have dimension $b_2(X) - 1 = 52$. For $n \geq 26$, the real forms of $\mathfrak{sp}_{2n}$ are $\mathfrak{sp}(p,q)$ with $p + q = n$. The smallest dimension of a real irreducible representation of $\mathfrak{sp}(p, q)$ with $p, q > 0$ is $4(p + q) = 4n$, which is larger than $b_2(X) - 1 = 52$. Furthermore, for $n = 26$, we do have the split real form $\mathfrak{sp}_{52}$ whose standard representation has dimension $52$. This representation preserves a skew-symmetric form, whereas our Hodge representation must preserve a symmetric form, so we can eliminate this Lie algebra as well. Finally, for all real split forms $\mathfrak{sp}_{2n, \mathbb{R}}$ with $n > 26$, the lowest dimensional nontrivial irreducible representation has dimension larger than $52$, so we can eliminate these Lie algebras from consdieration as well. Hence, we can eliminate all of $C_n$ from consideration for $\mathfrak{h}_{\mathbb{C}}$.

\vspace{2mm}

\subsubsection{\textbf{$D_n = \mathfrak{so}_{2n}$}} The fundamental weights $\omega_1, ..., \omega_n$ have associated irreducible representations,
\[
V(\omega_i) = \bigwedge^i\mathbb{C}^{2n}
\]
for $1 \leq i \leq n - 2$. $V(\omega_{n-1})$ and $V(\omega_{n})$ are spin representations, each of dimension $2^{n-1}$. Again, as $b_2(X) - 1 = 52$ is not a power of $2$, we can ignore $V(\omega_{n-1})$ and $V(\omega_{n})$ from consideration. Now, for $1 \leq i \leq n-2$,
\[
\text{dim}_{\mathbb{C}}V(\omega_i) = \binom{2n}{i}
\]
and for $i \geq 2$, $\text{dim}_{\mathbb{C}}V(\omega_i) > b_2(X) - 1 = 52$ for $n > 5$. Since our rank-lower bound for the family $D_n$ is $n \geq 5$, we need only consider $n = 5$ for $V(\omega_2), ..., V(\omega_{n-2})$. In this case, $\text{dim}_{\mathbb{C}}V(\omega_2) = \binom{10}{2} = 45$, whereas $\text{dim}_{\mathbb{C}}V(\omega_k) > 52$ for $k > 2$. Therefore, we need only consider $V(\omega_1)$ which has dimension $2n$. Thus, the only possibility for $\mathfrak{h}_{\mathbb{C}}$ is $\mathfrak{so}(52)_{\mathbb{C}}$. 

\vspace{2mm}

For the exceptional simple Lie algebras $\mathfrak{g}_2, \mathfrak{e}_6, \mathfrak{e}_7, \mathfrak{e}_8,$ and $\mathfrak{f}_4$, we use the relevant OEIS sequence which lists the irreducible dimensions of each simple Lie algebra in increasing order. Doing so, we find that the only exceptional Lie algebra that has an irreducible representation of dimension $b_2(X) - 1 = 52$ is $\mathfrak{f}_4$, and the only irreducible representation of this dimension is the adjoint representation.

All in all, we find that the only options for $\mathfrak{h}_{\mathbb{C}}$ are $\mathfrak{sl}_{52, \mathbb{C}}$, $\mathfrak{f_4}$, and $\mathfrak{so}(52, \mathbb{C})$.

\vspace{2mm}

\subsection{The numerology of $M_6$}

\vspace{2mm}

Analogous to $M_5$, we have that $M_6$ has dimension $68$, and $\text{dim}(Z) \geq 59$. Thus, the rank-lower bound for $A_n$ in the case of $M_6$ is $n \geq 6$. We compile a table of rank-lower bounds as in the case of $M_5$,

\begin{table}[ht]
    \centering 
    \caption{Rank-Lower Bound for Each Simple Family in Case $M_6$} 
    \label{tab:my_table} 
    
    \begin{tabular}{|l|r|}
        \hline
        Family &  Rank-Lower Bound \\
        \hline
        $A_n$ & $n \geq 6$ \\ 
        \hline
        $B_n$ & $n \geq 6$\\
        \hline
        $C_n$ & $n \geq 6$\\
        \hline
        $D_n$ & $n \geq 6$\\
        \hline
    \end{tabular}
\end{table}

\vspace{2mm}

As in the case of $M_5$, we can compute the $n$ for each family for which height $2$ irreducible representations have dimension less than or equal to $b_2(X) - 1 = 105$. We use the results in \cite{GGS17} and get,

\begin{table}[ht]
    \centering 
    \caption{Rank-Lower Bound + Height Upper Bound for Each Simple Family in Case $M_6$} 
    \label{tab:my_table} 
    
    \begin{tabular}{|l|c|r|}
        \hline
        Family &  Rank-Lower Bound & Height-2 Upper Bound \\
        \hline
        $A_n$ & $n \geq 6$ & $n \leq 14$ \\ 
        \hline
        $B_n$ & $n \geq 6$ & $n \leq 6$ \\
        \hline
        $C_n$ & $n \geq 6$ & $n \leq 7$\\
        \hline
        $D_n$ & $n \geq 6$ & $n \leq 7$\\
        \hline
    \end{tabular}
\end{table}

\vspace{2mm}

We check, using \cite{garibaldi} that there are no height 2 irreducible representations of $A_n$ of dimension $b_2(X) - 1 = 105$ for $n \in \{6,...,12\}$, so we are only left with $A_{13} = \mathfrak{sl}_{14}$ and $A_{14} = \mathfrak{sl}_{15}$ as candidates (and indeed there are two irreducible height-2 representations of each of $\mathfrak{sl}_{14}$ and $\mathfrak{sl}_{15}$ of dimension $b_2(X) - 1 = 105$). Similarly, we can check that $B_6$ has no height 2 irreducible representation of dimension $105$. $C_6$ also has no such representation, but $C_7$ does, and it is the adjoint representation. We can also check that $D_6$ and $D_7$ have no such representations.

\vspace{2mm}

It remains to check the height 1 representations for each of these families, as well as the representations of the exceptional simple Lie algebras. We do so completely analogously to the degree 5 case, and so we leave out the details of these computations. In any case, we are left with the candidates $\mathfrak{sl}_{105, \mathbb{C}}, \mathfrak{sp}_{14, \mathbb{C}}, \mathfrak{sl}_{15, \mathbb{C}}$, and $\mathfrak{so}_{105, \mathbb{C}}$ for $\mathfrak{h}_{\mathbb{C}}$.


\printbibliography


\end{document}